\documentclass[10pt]{article}
\usepackage{amstext}
\usepackage{amssymb}
\usepackage{amsmath}
\usepackage{amsthm}
\usepackage{mathtools}
\usepackage{mathdots}
\usepackage{pgfplots}
\pgfplotsset{compat=1.18}
\usetikzlibrary{patterns}

\usepackage{mathrsfs}
\usepackage{float}

\usepackage{graphics,graphicx}
\usepackage{color}

\usepackage{tikz}
\usetikzlibrary{shapes, arrows, positioning}

\usepackage[T2A]{fontenc}
\theoremstyle{plain}
\newtheorem{theorem}{Theorem}[section]
\newtheorem{lemma}[theorem]{Lemma}

\newtheorem{corol}[theorem]{Corollary}

\theoremstyle{definition}
\newtheorem{definition}[theorem]{Definition}
\newtheorem{note}[theorem]{Remark}
\newtheorem{remark}[theorem]{Remark}
\newtheorem{example}[theorem]{Example}

\newcommand{\R}{\mathbb{R}}
\newcommand{\CC}{\mathbb{C}}
\newcommand{\NF}{\mathbb{N}_0}
\newcommand{\TP}{\operatorname{TP}}
\newcommand{\STP}{\operatorname{STP}}
\newcommand{\ASTP}{\operatorname{ASTP}}

\newcommand{\eps}{\varepsilon}

\newcommand{\then}{\Rightarrow}

\newcommand{\ceil}[1]{\left\lceil #1\right\rceil}
\newcommand{\floor}[1]{\left\lfloor #1\right\rfloor}
\newcommand{\brac}[1]{\left( #1\right)}
\newcommand{\figured}[1]{\left\{ #1\right\}}
\newcommand{\abs}[1]{\left| #1\right|}
\newcommand{\norm}[1]{\left|\left| #1\right|\right|}

\renewcommand{\leq}{\leqslant}
\renewcommand{\geq}{\geqslant}

\begin{document}
\vspace{\baselineskip}

\vspace{\baselineskip} \thispagestyle{empty}

\title{Polynomial zero localization via structured total positivity}

\author{
Olga Kushel\thanks{The work of O.\,Kushel and R. Znak was supported by the State Research Program "Convergence-2030" of the NAS of Belarus (assignment 1.08.2)}
\\
\small Institute of Mathematics of\\
\small the NAS of Belarus\\
%\small Surganova 11,\\
\small Minsk, 220072, Republic of Belarus\\
\small Email: {\tt kushel@mail.ru}
 \and
Roman Znak
\\
\small Institute of Mathematics of\\
\small the NAS of Belarus\\
%\small Surganova 11,\\
\small Minsk, 220072, Republic of Belarus\\
\small Email: {\tt romanznak2001@gmail.com}
}

\maketitle

\vspace{5mm}

\begin{abstract}
This paper addresses the problem of polynomial zeros localization by establishing strict zero-exclusion sectors $\mathbb{C}_{\theta} \subset \mathbb{C}$. For a real polynomial $f(x) \in \mathbb{R}[x]$ admitting an exact $M$-interlaced factorization $f(x) = p(x)g(x^M)$ with $\deg(g) \geq 0$, we derive log-concavity ratio conditions that guarantee zero localization outside these specified regions. 
\end{abstract}

\vspace{2mm}

\vspace{2mm}

\vspace{5mm}

\section*{Introduction} The geometric localization of polynomial zeros is a foundational problem in classical mathematical analysis, with deep roots extending to the seminal works of Gauss, Cauchy, and Hermite and many others (see the classical monographs \cite{MAR}, \cite{Fisk}). An "inverse" problem of establishing zero-free regions, such as half-planes, sectors, or disks, serves as a critical analytical engine for stability verification in linear dynamical systems (see \cite{GANT}, \cite{HJ}, \cite{LA} for the classical results of Lyapunov and Schur and \cite{MAT} for the recent results on fractional-order systems).  

It is well-known, that a polynomial with positive coefficients do not have positive zeros, moreover, there is a zero-exclusion sector around the positive direction of the real axis (see \cite{CT}). Classical criteria, such as Routh--Hurwitz (see, for example, \cite{HT}, \cite{HOL}) and Aissen--Edrei--Schoenberg--Whitney (see \cite{AE}) connects polynomial zero localization to the positivity of "special" minors of its generalized Hurwitz matrix $H_M$, for $M=2$ and $M=1$, respectively. These results were generalized in \cite{HKK} (see \cite{HKK}, Theorems 4 and 15), where it was shown how to establish whether a polynomial $f(x) = \sum_{i = 0}^n a_ix^{n-i} \in {\mathbb R}[x]$ has no zeros in the conic sector
$$\mathbb C_M=\{z\in\mathbb C:|\arg z|< \frac{\pi}{M}\}.$$
by checking the positivity of a finite number of minors constructed from the coefficients $a_i$ of $f$.

However, these elegant results are computationally brutal and often yield highly conservative approximations when applied to polynomials featuring asymmetric gaps, lacunary structures, or localized structural constraints. A simple sufficient condition which allows to avoid calculation of large-order minor was provided in \cite{HUT}, \cite{KUR} for $M=1$, \cite{DIP}, \cite{KV1}, also \cite{KL}, \cite{LS} and others for $M=2$. The conditions were given in terms of log-concave ratios $\alpha_i = \frac{a_i^2}{a_{i-1}a_{i+1}}$, $i = 1, \ \ldots, \ n-1$ and their consecutive products. Summarizing the main results for $M=1$ and $M=2$ yields the following statement: if all coefficients of $f(x)$ are positive and the log-concave ratios satisfy the inequalities $$\alpha_{i}\geq \sigma (M),\quad i=1,\dots ,n-1,$$ then $f(x)$ has no zeros in $\mathbb{C}_{M}$. Note that for $M=1$, this implies that all zeros of $f(x)$ are real and negative. Handelman (see \cite{HAND}) extended these type results, establishing
\begin{equation*}
        \alpha(f) : = \min_{1 \leq i \leq n-1}\alpha_i. 
    \end{equation*} 
He stated, that when the parameter $\alpha(f) > 1.45$ is large enough to guarantee polynomial stability, all zeros are confined to the left half-plane. More precisely, there exists a bounding function $\alpha_0(\theta)$ for $\frac{\pi}{2} \leq \theta \leq \pi$ such that enforcing $\alpha(f) \geq \alpha_0(\theta)$ guarantees a sharper localization of the polynomial zeroes within the narrower conical sector $\vert{}\arg z\vert{} \geq \theta$.

However, all these results were formulated for dense polynomials without zero coefficients.
To deal with lacunary polynomials and with polynomials whose coefficients are taken from some restricted sets, we use factorization techniques to exploit rotational symmetries within a polynomial. In particular, we consider the $M$-interlaced structural factorization, where a high-degree polynomial $f(x) \in \mathbb{R}[x]$ can be neatly decomposed into a product $f(x) = p(x)g(x^M)$ for some positive integer $M$. The $M$-interlaced factorization is of independent interest across computational algebra, filter design, and control systems, as evidenced by its role, e.g. in approximate GCD algorithms \cite{NAG} and minimax graph-filter constructions \cite{TL}. To achieve precise spectral localization, by decoupling the components $p(x)$ and $g(x)$, we apply sharp log-concavity ratio conditions directly to their coefficients. These localized constraints guarantee that the zeros of the global polynomial are strictly excluded from several prescribed conical sectors.

The main contribution of this work consists of two parts.
\begin{enumerate}
\item[\rm 1.] {\bf Dense polynomials with arbitrary coefficients}. We show (Theorem \ref{HM_TP_DP}) that if the coefficients satisfy
 $$a_i a_{i+M-1} \geq \Bigl(4\cos^2\frac{\pi}{\nu+1}\Bigr)\,a_{i-1}a_{i+M},\qquad \nu=\Bigl\lfloor\frac{n+M-2}{M-1}\Bigr\rfloor,$$
then the generalized Hurwitz matrix $H_M(f)$ is totally positive, and consequently $f$ has no zeros in $\mathbb C_M$. A product condition over residue classes (Theorem \ref{NormalizationTh}) yields an even sharper sector bound. Extending the results of \cite{KV1}, \cite{HAND}, we find a zero-exclusion sector around the positive direction of the real axis, that is determined explicitly by the minimal log-concave ratio $\alpha(f)$ (see Theorem \ref{min}).
\item[\rm 2.] {\bf Lacunary and structured-coefficient polynomials.} When $f$ has large gaps or repeated coefficient values, the generalized Hurwitz matrix contains many zero entries. We introduce an $M$-interlaced factorization $f(x)=p(x)g(x^M)$ and show (Theorem \ref{critM}) that it exists nontrivially precisely when the arithmetic components of $f$ have a non-constant greatest common divisor. This factorization allows us to reduce the zero-localization problem for a lacunary polynomial to that of its {\it compression} $c(f)$, a polynomial of much lower degree (Section 5). In particular, if the compression has only negative zeros, then the zeros of $f$ are distributed on $M$ explicit rays (Theorem \ref{comp}).
\end{enumerate}

The paper is organized as follows. Section 1 establishes the necessary algebraic preliminaries concerning generalized Hurwitz matrices and their pseudo-block structure. Section 2 deals with the $M$-interlaced factorization of polynomials, including the criterion of its existence, and its effect on the factorization of their generalized Hurwitz matrices. Section 3 collects basic facts on total positivity. In Section 4, we prove the main zero-exclusion theorems for dense polynomials. Section 5 transfers these results to arithmetic lacunary polynomials via compression and establish general zero localization theorem for polynomials that admit $M$-interlaced factorization. Finally, Section 6 sketches applications to fractional differential equations and to Kessler-type control systems.

\section{Generalized Hurwitz matrices}
\subsection{General definition}
For a polynomial
\begin{equation*}
    f(x) = a_0 x^n + a_1 x^{n - 1} + \dots + a_{n - 1} x + a_n = \sum\limits_{i = 0}^n a_i x^{n - i}, \qquad a_0 > 0,
\end{equation*}
we consider an infinite-dimensional {\it generalized Hurwitz matrix} $H_M(f)$ with natural parameter $M$ (see \cite{GS}, also \cite{PINK} and \cite{HKK})
\begin{equation} \label{Gen_Hurwitz}
    H_M(f) = \{h_{ij}\}_{i, j = 1}^{\infty}, \qquad h_{ij} := \begin{cases}
        a_{Mj - i}   & \text{if} \ 0 \leq Mj - i \leq n; \\
        0 \  & \ \text{otherwise.}
    \end{cases}
\end{equation}
This matrix can be written as
\begin{equation*}
    H_M(f) = 
    \begin{pmatrix} 
        a_{M - 1} & a_{2M - 1} & a_{3M - 1} & a_{4M - 1} & \cdots \\
        a_{M - 2} & a_{2M - 2} & a_{3M - 2} & a_{4M - 1} & \cdots \\
        \vdots & \vdots & \vdots & \vdots & \ddots \\
        a_0 & a_M & a_{2M} & a_{3M} & \cdots \\
        0 & a_{M - 1} & a_{2M - 1} & a_{3M - 1} & \cdots \\
        \vdots & \vdots & \vdots & \vdots & \ddots \\
        0 & a_0 & a_M & a_{2M} & \cdots \\
        0 & 0 & a_{M - 1} & a_{2M - 1} & \cdots \\
        \vdots & \vdots & \vdots & \vdots & \ddots \\
    \end{pmatrix}
\end{equation*}
For $M = 1$, Formula \eqref{Gen_Hurwitz} gives well-known upper triangle Toeplitz matrix:
%\textcolor{red}{ Formula \eqref{Gen_Hurwitz} gives the Toeplitz upper triangle matrix of the polynomial $f(x)$}:
\begin{equation*}
    H_1(f) = 
    \begin{pmatrix} 
        a_{0} & a_{1} & a_{2} & a_{3} & \cdots \\
        0 & a_{0} & a_{1} & a_{2} & \cdots \\
        0 & 0 & a_{0} & a_{1} & \cdots \\
        0 & 0 & 0 & a_{0} & \cdots \\
        \vdots & \vdots & \vdots & \vdots & \ddots \\
    \end{pmatrix}
\end{equation*}
For $M = 2$, it gives a "usual" Hurwitz matrix that is a tool of the well-known Routh-Hurwitz criterion of polynomial stability (see \cite{ASN} and \cite{GANT}):

\begin{equation*}
    H_2(f) = 
    \begin{pmatrix} 
        a_{1} & a_{3} & a_{5} & a_{7} & \cdots \\
        a_{0} & a_{2} & a_{4} & a_{6} & \cdots \\
        0 & a_{1} & a_{3} & a_{5} & \cdots \\
        0 & a_{0} & a_{2} & a_{4} & \cdots \\
        \vdots & \vdots & \vdots & \vdots & \ddots \\
    \end{pmatrix}.
\end{equation*}

\subsection{Pseudo-block representation of $H_M$}
It is easy to notice that all the coefficients of the polynomial $f$ are concentrated in the first $M$ lines and the first $K:=\left\lfloor \frac{n}{M}\right\rfloor + 1$ columns of $H_M(f)$. So we provide the following definition.
\begin{definition}
    Given a polynomial $f(x)$ with $\deg(f) = n$, a positive integer $M \ge 2$, and $K := \lfloor \frac{n}{M} \rfloor + 1$, we call the $M \times K$ rectangular submatrix $\widehat{H}_{M}$ of $H_M$ a \textit{leading pseudo-block} if it is formed by the intersection of rows $1, \ldots, M$ and columns $1, \ldots, K$:
    $$\widehat{H}_{M} = \begin{pmatrix} 
        a_{M - 1} & a_{2M - 1} & ... \\
        a_{M - 2} & a_{2M - 2} & ... \\
        \vdots & \vdots & \ddots \\
        a_0 & a_M & ...\\
    \end{pmatrix}.$$
\end{definition}

Note, that if $M = 1$, the leading pseudo-block is just the coefficient row-vector of $f(x)$:
$$\widehat{H}_{1} = (a_0, \ a_1, \ \ldots, \ a_n).$$
In the case, when $M = n+1$, we obtain a column-vector:
$$\widehat{H}_{n+1} = (a_n, \ a_{n-1}, \ \ldots, \ a_0)^T.$$

Hence, $H_M$ admits the following pseudo-block representation: 
\begin{equation} \label{Hurwitz_by_matrix}
    H_M(f) := 
    \begin{pmatrix} 
        \widehat{H}_{M} & \bar{0} & \bar{0} & \cdots \\
        \bar{0} & \widehat{H}_{M}& \bar{0} & \cdots \\
        \bar{0} & \bar{0} & \widehat{H}_{M} & \cdots \\
        \vdots & \vdots & \vdots & \ddots \\
    \end{pmatrix}, \ \text{where} \ 
    \bar{0} = (\underbrace{0, \ \ldots, \ 0}_{M})^T.
\end{equation}

Since the leading pseudo-block $\widehat{H}_{M}$ contains all the information about the polynomial $f$, the following statement is correct.

 \begin{lemma}\label{MatToPoly}
    Let $M, \ K \ge 1$, and let ${\mathcal M}^{M \times K}$ denote the space of $M \times K$ complex matrices. Let $v_M(x) = (1, x, \ldots, x^{M-1})^T$ and $w_K(x) = (x^{K-1}, \ldots, x, 1)^T$. Then there exists a unique bijection between the matrix ${\mathbf A} = \{a_{i,j}\} \in {\mathcal M}^{M \times K}$ forming the leading pseudo-block of a generalized Hurwitz matrix $H({\mathbf A})$ and a polynomial of degree at most $M K - 1$. Specifically, $H({\mathbf A})$ is the generalized Hurwitz matrix associated with a polynomial $f(x)$ up to a shift factor $x^s$ if and only if $f(x)$ admits the bilinear representation
    \begin{equation}\label{fA}
        f(x) = x^s v_M^T(x){\mathbf A}w_K(x^M).
    \end{equation}
\end{lemma}
\begin{proof}
($\Rightarrow$) To establish this direction, it suffices to observe that the index mapping 
\begin{equation*}
    \{1, \dots, M\} \times \{1, \dots, K\} \ni (i, j) \mapsto Mj - i \in \{0, \dots, MK - 1\}
\end{equation*}
is a bijection (cf. \cite{HKK}). Computing the bilinear product explicitly yields:
$$ f_{\mathbf A}(x) := v^T_M(x){\mathbf A}w_K(x^M) = \sum_{i = 1}^{M}\sum_{j = 1}^{K} a_{i, j} x^{i - 1} x^{M(K - j)} = \sum_{i = 1}^{M}\sum_{j = 1}^{K} a_{Mj - i} x^{MK - 1 - (Mj - i)}= $$
           $$= \sum_{l = 0}^{MK - 1}a_l x^{MK - 1 - l} = x^s \sum_{l = 0}^{MK - 1 - s}a_l x^{MK - 1 - l - s} = x^s f(x),
$$
where $a_l$ denotes the re-indexed matrix entries under the assignment $l := Mj - i$ (with $(i,j)$ enumerated appropriately), and $s \geq 0$ represents the smallest monomial power appearing in $f_{\mathbf A}(x)$.

$\Leftarrow$ Conversely, given any polynomial $f(x) = \sum_{l=0}^{n} a_l x^k$ of degree $n = MK - 1$ (or less, then the first coefficients $a_i$ are assumed to be $0$), the entries $a_{i,j}$ of its corresponding leading pseudo-block matrix ${\mathbf A} = \widehat{H}_{M}(f) \in {\mathcal M}^{M \times K}$ is uniquely determined by the coefficient mapping \eqref{Gen_Hurwitz}.
\end{proof}

\begin{corol}
    Given an arbitrary $n \times n$ matrix $\mathbf A = \{a_{ij}\}_{i,j = 1}^n$, there is a unique polynomial $f(x)$ with $\deg(f) = n^2 - 1$, such that $\widehat{H}_n(f) = {\mathbf A}$ and it is defined by Formula \eqref{fA} with $M= K = n$.
\end{corol}

\begin{example} Given a rank-one $M \times K$ matrix ${\mathbf A} = {\mathbf b}{\mathbf c}^T$, where ${\mathbf b} \in {\mathbb R}^M$, ${\mathbf c} \in {\mathbb R}^K$ and $b_Mc_1 \neq 0$:
    \begin{equation*}
        {\mathbf A} = 
        \begin{pmatrix} 
            b_1 c_1 & b_1 c_2 & \cdots & b_1 c_K \\ 
            b_2 c_1 & b_2 c_2 & \cdots & b_2 c_K \\ 
            \vdots  & \vdots  & \ddots & \vdots  \\ 
            b_M c_1 & b_M c_2 & \cdots & b_M c_K \\ 
        \end{pmatrix}
    \end{equation*}
   Applying Lemma \ref{MatToPoly}, we obtain the polynomial $f(x)$ constructed by the generalized Hurwitz matrix $H({\mathbf A})$ as follows:
    $$ f(x) = v_M^T(x) {\mathbf b} {\mathbf c}^T w_K(x^M)$$
  Taking into account that $w_1(x^M) = v_1^T(x) = (\ 1 \ )$, we obtain the following factorization:     
     $$ f(x) =( v_M^T(x) {\mathbf b} w_1(x^M))(v_1^T(x) {\mathbf c}^T w_K(x^M)) =$$ $$
        = (b_1 + b_2 x + \dots + b_{M - 1}x^{M - 2} + b_M x^{M - 1})(c_1 (x^M)^{K - 1} + c_2 (x^M)^{K - 2} + \dots + c_{K - 1}x^M + c_K) = $$ $$ \left(\sum\limits_{i = 1}^{M} b_i x^{i - 1}\right) \left(\sum\limits_{j = 1}^{K} c_j (x^M)^{K - j}\right) = f_{\mathbf b}(x) \cdot f_{{\mathbf c}^T}(x^M).
   $$
\end{example}

\begin{example}
    Let ${\mathbf d} \in {\mathbb R}^M$ defines the matrix $\mathbf A$ as follows:
    \begin{equation*}
        {\mathbf A} = 
        \begin{pmatrix} 
            0       & \cdots & 0             & d_M\\ 
            0       & \cdots & d_{M - 1} & 0 \\ 
            \vdots  & \iddots & \vdots        & \vdots \\ 
            d_1 & \cdots & 0             & 0\\ 
        \end{pmatrix}
    \end{equation*}
     Applying Lemma \ref{MatToPoly}, we obtain the polynomial $f(x)$
    \begin{equation*}
        f_{\mathbf A}(x) = d_1 x^{(M - 1)(M + 1)} + d_2 x^{(M - 2)(M + 1)} + \dots + d_{M - 1} x^{M + 1} + d_M = f_{\mathbf d}(x^{M + 1}).
    \end{equation*}
\end{example}

Recall the following important class of polynomials, where certain coefficients vanish (see \cite{HKK}).
\begin{definition}
    A polynomial $f(x)$ is called {\it arithmetic with difference $M$} if it can be represented in the following way:
    \begin{equation*}\label{arif}
        f(x) = x^s g(x^M) = \sum\limits_{\substack{0 \leq i \leq n \\ i \equiv s \ mod \ M}} a_i x^{n - i},
    \end{equation*}
    where $g(x) \in \R[x]$ and $0 \leq s < M$.
\end{definition}

Representation  \eqref{fA} shows that
$$f(x) = \sum_{s = 0}^{M-1}x^s\widehat{H}_{M}w_K(x^M) = \sum_{s= 0}^{M-1}f_s(x), $$
where $$f_s(x) = x^s\widehat{H}_{M}w_K(x^M) = \sum\limits_{\substack{0 \leq i \leq n \\ i \equiv s \ mod \ M}} a_i x^{n - i}$$ is an arithmetic polynomial with difference $M$ and residue $s$. Hence, we decompose $f(x)$ into a sum of arithmetic polynomials with full set of residues:
 \begin{equation}\label{dec}
     f(x) = f_0(x) + \ldots + f_{M-1}(x).
 \end{equation}
Decomposition \eqref{dec} can be obtained by another way. For each $s = 0, \dots, M - 1$, we define the operator $\mathcal{F}_s: {\mathbb R}[x] \mapsto {\mathbb R}[x]$, such that the $s$-th arithmetic polynomial $f_s(x)$ can be explicitly represented as follows:
\begin{equation}\label{form}
   f_s(x) = \mathcal{F}_s(f(x)) = \frac{1}{M}\sum_{k = 0}^{M - 1} \omega^{-sk} f(\omega^k x),
\end{equation}
where $\omega = e^{\frac{2 \pi}{M} i}$ denotes the primitive $M$-th root of unity. This representation follows directly from the discrete orthogonality property
\begin{equation*}
    \sum_{j=0}^{M-1} \omega^{kj} = \begin{cases}
        M, & \text{if } k \equiv 0 \pmod{M}, \\
        0, & \text{otherwise}.
    \end{cases}
\end{equation*}

\section{$M$-interlaced factorization of a polynomial and the corresponding factorization of $H_M$}
\subsection{$M$-interlaced factorization of a polynomial}
\begin{definition}
    Given a polynomial $f(x) = \sum_{i=0}^na_ix^{n-i}$, $a_i \in {\mathbb R}$, $a_0 > 0$, and a positive integer $M\geq 1$, we say, that it {\it admits an $M$-interlaced} factorization, if there exist two polynomials $p(x), \ g(x) \in {\mathbb R}[x]$, $\deg (f) \geq \deg(g) > 0$, such that \begin{equation}\label{Mfact} f(x) = p(x)g(x^M). \end{equation}
\end{definition}
Obviously, an $M$-interlaced factorization is not unique, and we are interested in the one with the maximal degree of $g(x)$.

It is easy to see that Decompositions \eqref{dec} for the polynomials $f(x)$ and $p(x)$ are connected as follows. For each $s = 1, \ \ldots, \ M-1$,
$$f_s(x) = p_s(x)g(x^M),$$ where $p(x) = \sum_{s=1}^{M-1}p_s(x)$ is Decompositions \eqref{dec} for $p(x)$.

Here, a natural question arises: \textit{for a given $M \geq 2$, when does a polynomial $f(x)$ admit an $M$-interlaced factorization, and how can it be constructed in practice?} The answer is given by the following theorem.

\begin{theorem}\label{critM}
    A polynomial $f(x) = \sum_{i=0}^n a_i x^{n-i}$ with $a_0, a_n \neq 0$ admits an $M$-interlaced factorization if and only if 
    \begin{equation}\label{GcdCondition}
        \deg\left(\gcd(f_0, f_1, \ldots, f_{M-1})\right) > 0,
    \end{equation} 
    where $f_0, \ldots, f_{M-1}$ are the arithmetic polynomials from Decomposition \ref{dec}. This factorization is given by $f(x) = p(x)g(x^M)$, where 
    \begin{equation}\label{MaximalG}
        g(x^M) = \gcd(f_0, f_1, \ldots, f_{M-1})
    \end{equation}
    is the unique monic polynomial factor of highest degree, meaning that any other factor $\hat{g}(x)$ satisfying $f(x) = \hat{p}(x)\hat{g}(x^M)$ must divide $g(x)$. 
\end{theorem}

\begin{proof} 
    ($\Rightarrow$) Suppose $f(x)$ admits an $M$-interlaced factorization $f(x) = p(x)g(x^M)$. For each $s = 0, \dots, M - 1$, we apply the operator $\mathcal{F}_s(\cdot)$, defined by Formula \eqref{form}, to obtain:
    \begin{equation*}
        f_s(x) = \mathcal{F}_s(f(x)) = \frac{1}{M}\sum_{k = 0}^{M - 1} \omega^{-sk} p(\omega^k x) g\left((\omega^k x)^M\right).
    \end{equation*}
    Since $\omega^{kM} = 1$ for all integers $k$, the component $g(x^M)$ remains invariant under the zeroes rotation, yielding $g\left((\omega^k x)^M\right) = g(x^M)$. Factoring this term out of the summation gives
    \begin{equation}\label{Fil}
        f_s(x) = \left[ \frac{1}{M}\sum_{k = 0}^{M - 1} \omega^{-sk} p(\omega^k x) \right] g(x^M) = \mathcal{F}_s(p(x)) g(x^M).
    \end{equation}
    Equation \eqref{Fil} demonstrates that the operator $\mathcal{F}_s(\cdot)$ preserves the $M$-interlaced multiplicand $g(x^M)$ across all components. It follows directly that $g(x^M)$ divides each $f_s$, implying $g(x^M)$ divides $\gcd(f_0, f_1, \dots, f_{M-1})$.
    
    Because the set $\{f_0, \ldots, f_{M-1}\}$ constitutes a full linear decomposition of $f(x)$ and $a_0 \neq 0$, these arithmetic components cannot all vanish simultaneously to zero. Thus, the greatest common divisor is well-defined and satisfies $\deg(\gcd(f_0, \dots, f_{M-1})) \geq \deg(g(x^M)) > 0$, establishing \eqref{GcdCondition}.
    
    ($\Leftarrow$) Conversely, suppose $\deg(\gcd(f_0, \dots, f_{M-1})) > 0$. Since the arithmetic polynomials $f_s(x)$ contain pairwise disjoint monomials structured modulo $M$, we have $G(x) := \gcd(f_0, \dots, f_{M-1})$ is structurally invariant under $\mathcal{F}_s$, satisfying $\mathcal{F}_0(G(x)) = G(x)$ and $\mathcal{F}_s(G(x)) = 0$ for all $s \neq 0$. These equalities imply the representation $G(x) = g(x^M)$, establishing formula \eqref{MaximalG}. Hence, for each $s = 0, \ldots, M-1$, the following factorization is valid: $f_s(x) = p_s(x)g(x^M).$ By summation, we obtain:
    \begin{equation*}
        f(x) = \sum_{s=0}^{M-1} f_s(x) = \left(\sum_{s=0}^{M-1} p_s(x)\right) g(x^M) = p(x)g(x^M).
    \end{equation*}
\end{proof}

Note that $\gcd(f_0, f_1, \ldots, f_{M-1})$ can be easily found in practice using any of the known algorithms (e.g. Jacobi--Perron \cite{BER}, Knuth \cite{KN} or generalized Euclidean algorithm \cite{HKK}).

\subsection{Factorization of a generalized Hurwitz matrix}
\begin{lemma}
    Let $f(x) = \sum_{i=0}^na_ix^{n-i}$ and $g(x) = \sum_{i=0}^mb_ix^{m-i}$, $a_0, b_0 \neq 0$. Then for any $M,K \in {\mathbb N}$: 
    \begin{equation*}
        H_M(f(x)) \cdot H_K(g(x)) = H_{MK}(f(x)g(x^M)).
    \end{equation*}
\end{lemma}
\begin{proof}
    Firstly, we prove:
    \begin{equation}\label{Toep}
        H_1(f(x)) \cdot H_1(g(x)) = H_1(f(x)g(x)).
    \end{equation}
    Indeed, let $\{c_{ij}\}_{i, j = 1}^{\infty} := H_1(f(x)) \cdot H_1(g(x))$. By the rules of matrix multiplication:
    \begin{equation*}
        c_{ij} = 
        \begin{dcases}
            \sum\limits_{k = 0}^{j - i} a_{j - i - k}b_{k} & \text{if} \quad i \leq j \\
            0  & \text{otherwise.}
        \end{dcases}
    \end{equation*}    
    From the other side, by the rules of the polynomial multiplication
    \begin{equation*}
        f(x)g(x) = \sum\limits_{d = 0}^{n+m} \brac{\sum\limits_{k = 0}^{d} a_{d - k}b_{k}} x^{n+m - d}.
    \end{equation*}
    Using Formula  \eqref{Gen_Hurwitz} and comparing, we complete the proof of \eqref{Toep}.
    
    Then, for any $M \in {\mathbb N}$, it is easy to check that
    $$
        H_M(1) \cdot H_1(g(x)) = 
        \begin{pmatrix} 
            0 & 0 & 0 & 0 & 0 & 0 & \cdots \\
            \vdots & \vdots & \vdots & \vdots & \vdots & \vdots & \cdots \\
            1 & 0 & 0 & 0 & 0 & 0 & \cdots \\
            0 & 0 & 0 & 0 & 0 & 0 & \cdots \\
            \vdots & \vdots & \vdots & \vdots & \vdots & \vdots & \cdots \\
            0 & 1 & 0 & 0 & 0 & 0 & \cdots \\
            \vdots & \vdots & \vdots & \vdots & \vdots & \vdots & \ddots \\
        \end{pmatrix} 
        \begin{pmatrix} 
            a_{0} & a_{1} & a_{2} & a_{3} & a_{4} & a_{5} & \cdots \\
            0 & a_{0} & a_{1} & a_{2} & a_{3} & a_{4}&  \cdots \\
            0 & 0 & a_{0} & a_{1} & a_{2} & a_{3} & \cdots \\
            0 & 0 & 0 & a_{0} & a_{1} & a_{2}& \cdots \\
            0 & 0 & 0 & 0 & a_{0} & a_{1}& \cdots \\
            0 & 0 & 0 & 0 & 0 & a_{0}& \cdots \\
            \vdots & \vdots & \vdots & \vdots & \vdots & \vdots & \ddots \\
        \end{pmatrix} = $$ $$ \begin{pmatrix} 
            0 & 0 & 0 & 0 & 0 & 0 & \cdots \\
            \vdots & \vdots & \vdots & \vdots & \vdots & \vdots & \cdots \\
            a_{0} & a_{1} & a_{2} & a_{3} & a_{4} & a_{5} & \cdots \\
            0 & 0 & 0 & 0 & 0 & 0 & \cdots \\
            \vdots & \vdots & \vdots & \vdots & \vdots & \vdots & \cdots \\
            0 & a_{0} & a_{1} & a_{2} & a_{3} & a_{4} & \cdots \\
            \vdots & \vdots & \vdots & \vdots & \vdots & \vdots & \ddots \\
        \end{pmatrix} = H_M(g(x^M)).
$$
  Again, the direct verification and Formula \eqref{Gen_Hurwitz}  shows that for any $M, K \in {\mathbb N}$, the following identities hold:
    \begin{equation*}
        H_1(f(x)) \cdot H_K(1) = H_K(f(x)) \qquad \mbox{and} \qquad H_M(1)H_K(1) = H_{MK}(1).
    \end{equation*}
 Summarizing the previous parts, we obtain for any $M, \ K \in {\mathbb N}$.
    \begin{gather*}
        H_M(f(x)) \cdot H_K(g(x)) = H_1(f(x)) \cdot H_M(1) \cdot H_1(g(x)) \cdot H_K(1) = H_1(f(x)) \cdot H_M(g(x^M)) \cdot H_K(1) = \\
        = H_1(f(x)) \cdot H_1(g(x^M)) \cdot H_M(1) \cdot H_K(1) = H_1(f(x)g(x^M)) \cdot H_{MK}(1) = H_{MK}(f(x)g(x^M)).
    \end{gather*}
\end{proof}

In particular, the result from \cite[p. 456, Th. 1.43]{HT} can be written in the following form:
    \begin{equation*}
        H_2(f(x)) \cdot H_1(g(x)) = H_{2}(f(x)g(x^2)).
    \end{equation*}
\begin{remark} Generalized Hurwitz matrices are independently introduced in \cite{AW}, with a view to applications to interlacing families of formal power series. A more general statement concerning the further generalizations of $H_M$ and their products is considered in \cite[p. 7, Th. 4.3]{AW}.
\end{remark}

\section{Basic facts on total positivity}

The basic concepts and notation used throughout this section are adopted from \cite{PINK} and \cite{GANT}.
\begin{definition}
A matrix $\mathbf A$ is said to be {\it totally positive} (${\mathbf A} \in \TP$) if all of its minors are non-negative, and {\it strictly totally positive} (${\mathbf A} \in \STP$) if all of its minors are strictly positive.
\end{definition}

However, the matrix $H_M(f)$ cannot belong to STP due to the structural zeros required by its definition \eqref{Gen_Hurwitz}. The closest suitable subclass of TP to STP consists of {\it almost strictly totally positive} matrices. Following \cite[p.~231, Def.~3.1]{GMP}, a matrix ${\mathbf A} \in \TP$ is called {\it almost strictly totally positive} (${\mathbf A} \in \ASTP$) if it satisfies the following two conditions:
\begin{enumerate}
\item[(1)] Every contiguous minor satisfies
\begin{equation*}A\left(\begin{matrix}i&i+1&\dots &i+k-1\\ j&j+1&\dots &j+k-1\end{matrix}\right)>0\end{equation*}
if and only if $a_{i + s, j + s} > 0$ for all $s = 0, \dots, k - 1$.
\item[(2)] If a row (respectively, column) contains no positive entries, then all rows below it (respectively, columns to the right of it) also contain no positive entries.
\end{enumerate}
The following characterization was also established in \cite[p.~232, Theorem~3.1]{GMP}:
\begin{theorem}\label{ASTPcoinside}
If ${\mathbf A} \in ASTP$, then any minor of A is positive if and only if its diagonal entries are positive.
\end{theorem}
Note that a matrix in TP satisfying both condition (2) and the characterization in Theorem~\ref{ASTPcoinside} necessarily belongs to ASTP (see \cite[pp.~23--24]{PINK}, where ASTP is defined directly in this manner).

Finally, recall the fundamental topological property that {\it the closure of STP coincides with TP} \cite[p.~42, Th.~2.6]{PINK}. Combining the equality $\overline{\STP} = \TP$ with the inclusions $\STP \subset \ASTP \subset \TP$ immediately yields \begin{equation}\label{STPtopology}\overline{\STP} = \overline{\ASTP} = \TP. \end{equation}

Verifying the total positivity of a given matrix is generally a difficult, computationally demanding task. To simplify this verification, Craven and Csordas \cite{CC} introduced a convenient sufficient condition. Here, we present this result in the sharpened form subsequently obtained by Katkova and Vyshnyakova
(see \cite[p. 1084, Th. 1]{KV2}):

\begin{theorem}\label{KV}
    Let ${\mathbf A} = \{a_{ij}\}_{i, j = 1}^n$ be a matrix with positive entries. If
    \begin{equation}\label{Cr}
        a_{ij}a_{i + 1, j + 1} \geq c_n a_{i, j + 1}a_{i + 1, j}, \qquad \mbox{where} \qquad c_n = 4 \cos^2\frac{\pi}{n + 1}
    \end{equation}
  for each $1 \leq i, j \leq n-1$, then ${\mathbf A} \in \TP$. Furthermore, if Inequality \eqref{Cr} is strict then $A \in \STP$.
\end{theorem}
Note, that the constant $c_n$ in \eqref{Cr} is shown to be sharp.

In the case of structured matrices $H_M$, $M \geq 1$, direct application of Theorem \ref{KV} is precluded because $H_M$ necessarily contains zero entries. To overcome this limitation, Dimitrov and Pe\~{n}a \cite[p. 214, Theorem 1]{DIP} established a generalization applicable to matrices with non-negative entries.
Note, that proof of Dimitrov \& Pe\~{n}a doesn't specify their constant and reference on Craven and Csordas formulation of theorem \cite[p. 23, Theorem 2.2]{CC}. Also note, that the proof by Dimitrov and Peña does not explicitly specify the value of the constant $c_n$, relying instead on the original formulation of the theorem by Craven and Csordas \cite[p. 23, Theorem 2.2]{CC}. In that context, the constant $c_n$ is defined (independently on $n$) as the unique real root of the equation $c^3 - 5c^2 + 4c - 1 = 0$, which yields $c_n \approx 4.0796$. 

To improve upon this result, we present a proof utilizing the sharpened constant derived from Theorem \ref{KV}. Although our argument structurally follows the reasoning of Dimitrov and Peña, the application of this tighter bound provides a more precise condition.

\begin{theorem}\label{DimPena}
    Let a matrix ${\mathbf A} = \{a_{ij}\}_{i, j = 1}^n$ satisfy:
    \begin{enumerate}
        \item[\rm 1.] $a_{ij} \geq 0$ and $a_{ii} > 0$ for all $1 \leq i, j \leq n$;
        \item[\rm 2.] if $a_{ij} = 0$, $i > j$, then $a_{hk} = 0$ for all $h \geq i$, $k \leq j$;
        \item[\rm 3.] if $a_{ij} = 0$, $i < j$, then $a_{hk} = 0$ for all $h \leq i$, $k \geq j$;
        \item[\rm 4.] if $a_{ij}a_{i + 1, j + 1} > 0$, then \begin{equation}\label{DP}a_{ij}a_{i + 1, j + 1} \geq c_n a_{i + 1, j}a_{i, j + 1} \qquad \mbox{for each} \qquad 1 \leq i, j \leq n-1,\end{equation} where $c_n$ is given by \eqref{Cr}; 
    \end{enumerate}
    then $\mathbf A$ is $\TP$. Moreover, if Inequality \eqref{DP} is strict then $\mathbf A$ is nonsingular $\ASTP$.
\end{theorem}
\begin{note}
    Clusters of zeros constructed according to Conditions (2) and (3) are referred to as {\it shadows}.
\end{note}
\begin{proof}
   For $k = 1, \ \ldots, \ n-1$, we denote
    \begin{equation*}
        D_k := \{(i, j) \in \{1, \ldots, n\}^2: a_{ij} = 0 \ \mbox{and} \ \abs{i - j} = k \}.
    \end{equation*}
    Given a matrix $\mathbf A$, satisfying Conditions 1-4, we construct a positive matrix ${\mathbf B} = \{b_{ij}\}_{i, j = 1}^n$ by the following rule:
    \begin{enumerate}
    \item[-] if $a_{ij} > 0$ then $b_{ij}:=a_{ij}$, that implies $b_{ii} = a_{ii}$ for all $i = 1, \ \ldots, \ n$;
    \item[-] if $(i,j) \in D_1$ then 
   $$ b_{ij} := \begin{cases}
           \sqrt{\cfrac{b_{j, j}b_{j+1, j + 1}}{c_n}} & \mbox{for } \ i = j+1; \\
           \sqrt{\cfrac{b_{i, i}b_{i + 1, i+1}}{c_n}} & \mbox{for } \ j = i+1. \\
       \end{cases} $$
  \item[-] if $(i,j) \in D_k$, $k = 2, \ \ldots, \ n-1$, then for $i = j+k$ we have $(i-1,j ), (i, j+1) \in D_{k-1}$ and $(i-1, j+1) \in D_{k-2}$, in the case when the corresponding elements $a_{i-1,j}, a_{i,j+1}$ and $a_{i-1,j+1}$ are zeros. Hence the positive elements $b_{i-1,j}, b_{i,j+1}$ and $b_{i-1,j+1}$ are already defined. The case $j = i+k$ is considered analogically, and we define by recursion:
      $$ b_{ij} = \begin{cases}
           \cfrac{b_{i - 1, j}b_{i, j + 1}}{c_n b_{i - 1, j + 1}}  & \mbox{for } \ i = j+k; \\
           \cfrac{b_{i, j - 1}b_{i + 1, j}}{c_n b_{i + 1, j - 1}} &\mbox{for } \ j = i+k.  \\
       \end{cases}$$
    \end{enumerate} Hence, we have replaced all zero entries of $\mathbf A$ with the entries $b_{ij}$ satisfying \eqref{DP}. After this, we define
   $${\mathbf B}(\eps) = \{b_{ij}(\eps)\}_{i,j = 1}^n, \qquad \mbox{where} \qquad b_{ij}(\eps) := \begin{cases}
           b_{ij} & \mbox{if} \  b_{ij} = a_{ij};\\
           b_{ij}\eps^{2^{\abs{i - j} - 1}}  & \mbox{otherwise}.
       \end{cases}
    $$
   It is not difficult to see that for all sufficiently small $\epsilon > 0$, the matrix ${\mathbf B}(\eps)$ satisfies the conditions of Theorem \ref{KV} with Inequality \eqref{Cr} being strict. Applying Theorem \ref{KV}, we get ${\mathbf B}(\eps) \in \STP$.  As $\lim_{\eps \to 0} \widetilde{B}_{\eps} = B$, we conclude by \ref{STPtopology} that $B \in \TP$.

    Assume now that Inequality \eqref{DP} is strict. We proceed by contradiction.
   Let $h > 1$ be the least integer for which there exists a submatrix $\widehat{\mathbf A}$ of $\mathbf A$, formed by consecutive rows and columns (we can use only those submatrices thanks to theorem \ref{ASTPcoinside}), such that $\det(\widehat{\mathbf A}) = 0$ and all diagonal entries of $\widehat{\mathbf A}$ are positive. Consequently, if Inequality \eqref{DP} holds strictly, there exists a positive constant $\tau$ such that
   $$ (\widehat{a}_{11} - \tau)\widehat{a}_{22} > c_n \widehat{a}_{12}\widehat{a}_{21}.$$
    So let
    \begin{equation*}
        \widehat{\mathbf A}_\tau := \widehat{\mathbf A} - \begin{bmatrix}
            \tau & 0 & 0 & \cdots \\
            0 & 0 & 0 & \cdots \\
            0 & 0 & 0 & \cdots \\
            \vdots & \vdots & \vdots & \ddots \\
        \end{bmatrix}
    \end{equation*}
    Note, that
    \begin{equation*}
        \widehat{\mathbf A}\begin{pmatrix}
            \hat{1} \\
            \hat{1}
        \end{pmatrix}:= \widehat{\mathbf A}_\tau \begin{pmatrix}
            2 & \cdots & h \\
            2 & \cdots & h
        \end{pmatrix} > 0
    \end{equation*}
    It means
    \begin{equation*}
        \det \widehat{\mathbf A}_\tau = (\widehat{a}_{11} - \tau)\widehat{\mathbf A} \begin{pmatrix}
            \hat{1} \\
            \hat{1}
        \end{pmatrix} + \sum\limits_{k = 2}^h (-1)^{k - 1}\widehat{a}_{kh} \widehat{\mathbf A} \begin{pmatrix}
            \hat{k} \\
            \hat{h}
        \end{pmatrix} = 
        \det \widehat{\mathbf A} - \tau \widehat{\mathbf A}\begin{pmatrix}
            \hat{1} \\
            \hat{1}
        \end{pmatrix} < \det \widehat{\mathbf A} = 0
    \end{equation*}
    And this contradiction finishes proof.
\end{proof}

\section{Magnitude-dependent zero-free sectors}

\subsection{Polynomial zero localization via total positivity of structured matrices}
We begin by reviewing key results on polynomial stability formulated using the Toeplitz matrix $H_1(f)$. First, we recall the classical theorem characterizing polynomials with all negative real zeros (see, for example \cite[p. 105, Th. 4.5]{PINK}).
\begin{theorem}\label{H1}
   Let $f(x) = \sum_{i=1}^n a_ix^{n-i}$ be a polynomial with (strictly) positive coefficients ($a_i > 0$, $i= 1, \ \ldots, \ n$). Then all zeros of $f(x)$ are real and negative if and only if $H_1(f)$ is totally positive.
\end{theorem}

In \cite{ASN} Asner, in \cite{KEM} Kemperman and later in \cite[p. 157, Th. 4.10]{AGT} Adm, Garloff \& Tyaglov established the following counterpart to this result, using the classical Hurwitz matrix $H_2(f)$:
\begin{theorem}\label{H2}
   Let $f(x) = \sum_{i=1}^n a_ix^{n-i}$ be a polynomial with positive coefficients. Then all zeros of $f(x)$ have non-positive real parts if and only if $H_2(f)$ is totally positive.
\end{theorem}

A generalized analogue of Kemperman's theorem for the matrix $H_M(f)$ was subsequently proved in \cite[Th. 4]{HKK}:
\begin{theorem}\label{GenHM}
     Let $f(x) = \sum_{i=1}^n a_ix^{n-i}$ be a polynomial with positive coefficients and $M$ be a positive integer, $M \leq n$. If the generalized Hurwitz matrix $H_M(f)$ is totally positive, then $f(x)$ has no zeros in the sector
$$ \mathbb{C}_{\frac{\pi}{M}} := \left\{z \in \mathbb{C} : \lvert\arg z\rvert < \frac{\pi}{M}\right\}.
$$
\end{theorem}
Theorems \ref{H2} and \ref{GenHM}  are extensions of Cowling \& Thron result \cite{CT}:
\begin{theorem}\label{CowlingThron}
    Polynomial $f(x) = \sum_{i=1}^n a_ix^{n-i}$ with $\deg f = n$ and positive coefficients has no zeros in sector $\mathbb{C}_{\frac{\pi}{n}}$.
\end{theorem}

In contrast to Theorems \ref{H1} and \ref{H2}, the last statement provides only a sufficient condition for polynomial zero localization.

\subsection{Sufficient conditions for total positivity of $H_M$}
First, recall the following statement (see \cite[p. 21, Lemma 2.1]{CC} and \cite[pp. 62-63, Lemma 2.19]{PINK}).
\begin{lemma}\label{c_lemma}
    Let ${\mathbf A} = \{a_{ij}\}_{i,j = 1}^n$ be a matrix with positive entries. If there exists a positive constant $c$ such that for all indices $i$ and $j$, $1 \leq i,j \leq n-1$
    $$a_{ij}a_{i+1,j+1}\geq ca_{i+1,j}a_{i,j+1}$$
    then for all indices $k$ and $l$, $1 \leq i + k \leq n$, $1 \leq j+l \leq n$, it follows that
$$a_{ij}a_{i+k,j+l}\geq c^{kl}a_{i+k,j}a_{i,j+l}.$$
\end{lemma}
The following result, established by Goodman and Sun (see \cite[Theorem 2.1]{GS}, also \cite[Theorem 15]{HKK}), shows that --- analogously to the case $M=2$ --- proving the total nonnegativity of the generalized Hurwitz matrix $H_{M}$ requires checking only a finite number of its special minors.

\begin{theorem}\label{HM_TP}
    Given a polynomial $f(x) = \sum_{i=0}^na_ix^{n-i}$, $a_i > 0$, its generalized Hurwitz matrix $H_M(f)$, $M \geq 2$ is almost strict totally positive if 
    \begin{equation*}
        H_M 
        \begin{pmatrix}
            k & k + 1 &  \cdots & k + r - 1 \\
            1 & 2     &  \cdots & r \\
        \end{pmatrix} > 0,
    \end{equation*}
    for all $k = 1, \dots, M - 1$ and $r = 1, \dots, \floor{\frac{n + k - 1}{M - 1}}$.
\end{theorem}

Now we state and prove the following result.

\begin{theorem}\label{HM_TP_DP}
   Given a polynomial $f(x) = \sum_{i=1}^na_ix^{n-i}$, $a_i > 0$, and a positive integer $M$, $2 \leq M \leq n$, let
    \begin{equation}\label{eq}
        a_i a_{i + M - 1} \geq \brac{4\cos^2 {\frac{\pi}{\nu + 1}}} a_{i - 1} a_{i + M}, \quad \nu = \floor{\frac{n + M - 2}{M - 1}}
    \end{equation}
    for all $i = 1, \dots, n - M$. Then the generalized Hurwitz matrix $H_M(f)$ is totally positive. Moreover, if the inequality above is strict, then $H_M(f)$ belongs to set of almost strict totally positive matrices.
\end{theorem}

\begin{proof} First, we prove this theorem assuming that the inequality sign in \eqref{eq} is strict.
     By Theorem \ref{HM_TP}, to establish total positivity of $H_M(f) = \{h_{ij}\}_{i, j = 1}^\infty$  it suffices to verify the positivity of the determinants of the submatrices
$$ H_M
        \begin{bmatrix}
            k & k + 1 & \cdots & k + r - 1 \\
            1 & 2     & \cdots & r \\
        \end{bmatrix}
  $$
    where $k = 1, \dots, M - 1$ and $r = 1, \dots, \floor{\frac{n + k - 1}{M - 1}}$.

 Fix the values of $k$ and $r$ and check the conditions of Theorem \ref{DimPena}. To check Condition 1, we need to demonstrate that the diagonal entries $h_{k+j-1,j}$, $j = 1, \ \ldots, r$ are positive. 
By construction (see \eqref{Gen_Hurwitz}), we have
 $$   H_M(f) = \{h_{ij}\}_{i, j = 1}^{\infty}, \qquad h_{ij} := \begin{cases}
        a_{Mj - i}   & \text{if} \ 0 \leq Mj - i \leq n; \\
        0 \  & \ \text{otherwise.}
    \end{cases}$$
Hence $$h_{k+j-1,j} = a_{Mj - (k+j-1)} = a_{Mj-k-j+1} = a_{(M-1)j - (k-1)}.$$
Since $k$ varies from $1$ to $M-1$, $j$ varies from $1$ to $r$ and $r$ varies from $1$ to $\floor{\frac{n + k - 1}{M - 1}}$, we obtain:
    \begin{gather*}
        \min_{k, j} ((M - 1)j - (k - 1)) = M - 1 - (M - 2) = 1; \\
        \max_{k, j} ((M - 1)j - (k - 1)) = \max_k\left((M - 1)\floor{\frac{n + k - 1}{M - 1}} - (k - 1)\right) \leq \\ \max_k\left((M - 1)\frac{n + k - 1}{M - 1} - (k - 1)\right) = n.
    \end{gather*}
    These estimates imply $h_{k+j-1,j} = a_{(M-1)j - (k-1)} > 0$ as polynomial coefficients and diagonal entries of $H_M \begin{bmatrix}
        k & k + 1 & \cdots & k + r - 1 \\
        1 & 2     & \cdots & r \\
    \end{bmatrix}$ are all positive. As soon as submatrices $H_M \begin{bmatrix}
        k & k + 1 & \cdots & k + r - 1 \\
        1 & 2     & \cdots & r \\
    \end{bmatrix}$ are constructed by consecutive rows and columns, their shadows do not contain any entries of the principal diagonal of any other submatrix also constructed by consecutive rows and columns. Hence, if a zero entry is located under the principal diagonal of the submatrix, then all the entries under it and to the left to it are zeros too; analogicaly if a zero entry is located up to the principal diagonal, then all the entries up and to the right to it are zeros. By Theorem \ref{DimPena}, it follows that the submatrices  $H_M
        \begin{bmatrix}
            k & k + 1 & \cdots & k + r - 1 \\
            1 & 2     & \cdots & r \\
        \end{bmatrix}$
      are nonsingular ASTP for all ${k = 1, \dots, M - 1}$ and for all ${r = 1, \dots, \floor{\frac{n + k - 1}{M - 1}}}$. Therefore, $H_M(f)$ is itself ASTP.

To prove the theorem for the case of non-strict inequality, we perturb the polynomial $f(x)$ by defining
\begin{gather*}
    f_{\eps}(x) = \sum\limits_{k = 0}^n a_k (1 + \eps)^{-\frac{k (k + 1)}{2}} x^{n - k} = \\ = \frac{a_0}{(1 + \eps)^{0}} x^n + \frac{a_1}{(1 + \eps)^{1}} x^{n - 1} + \frac{a_2}{(1 + \eps)^{1 + 2}} x^{n - 2} + \ldots + \frac{a_n}{(1 + \eps)^{1 + 2 + \ldots + n}}.
\end{gather*}
It is easy to see that $f_{\eps}(x)$ satisfies Inequality \eqref{eq} in its strict form. Since $H_M(f_{\eps}) \in \ASTP$ for all $\eps > 0$ and $H_M(f_{\eps}) \to H_M(f)$ as $\eps \to 0$, it follows by continuity that $H_M(f) \in \TP$.
\end{proof}

\begin{corol}
    For the polynomial $f(x) = a_0 x^n + a_1 x^{n - 1} + \dots + a_n$, $a_i > 0$ and $M \geq 2$, let
    \begin{equation}\label{eq2}
        a_i^2 \geq \brac{4\cos^2 {\frac{\pi}{\nu + 1}}}^{\frac{1}{M}} a_{i - 1} a_{i + 1}, \quad \nu = \floor{\frac{n + M - 2}{M - 1}}
    \end{equation}
    holds for all $i = 1, \dots, n - 1$. Then the generalized Hurwitz matrix $H_M(f)$ is totally positive.
\end{corol}
\begin{proof}
Consider the Toeplitz matrix $H_1(f) = \{h_{ij}\}_{i, j = 1}^{\infty}$, where $h_{ij} = a_{j - i}$ for $0 \leq j - i \leq n$ and $h_{ij} = 0$ otherwise. In terms of the matrix entries, Condition \eqref{eq2} takes the form
\begin{equation*}
        h_{ij}h_{i + 1, j + 1} > 0 \qquad \then \qquad h_{ij}h_{i + 1, j + 1} \geq c h_{i + 1, j}h_{i, j + 1}
    \end{equation*}
    where $c = \brac{4\cos^2 {\frac{\pi}{\nu + 1}}}^{\frac{1}{M}}$. Applying Lemma~\ref{c_lemma} to $H_1(f)$ yields
\begin{equation*} h_{ij}h_{i + 1, j + 1} \geq c\, h_{i + 1, j}h_{i, j + 1} \qquad \then \qquad h_{ij}h_{i + 1, j + M} \geq c^{M} h_{i + 1, j}h_{i, j + M}, \end{equation*}
provided that $h_{ij}h_{i + 1, j + M} > 0$. Recall that $H_M(f) = H_1(f)H_M(1) = \{h_{i, Mj}\}_{i, j = 1}^\infty = \{u_{ij}\}_{i, j = 1}^\infty$, where $u_{ij} = h_{i, Mj} = a_{Mj - i}$. Replacing the index $j$ with $Mj$ in the preceding inequality, we obtain\begin{equation*}
        u_{ij}u_{i + 1, j + 1} \geq \brac{4 \cos^2 {\frac{\pi}{\nu + 1}}} u_{i + 1, j}u_{i, j + 1},
    \end{equation*}
    Noting $h_{i, Mj} = u_{ij} = a_{Mj - i}$ according to theorem \ref{HM_TP_DP} we get total positivity of $H_M(f)$.
\end{proof}

\subsection{Sufficient conditions for polynomial zero localization}

For a given pair of positive integers $n, \ M$, where $2 \leq M \leq n$, we define the real-valued function $c$ as follows:
$$c_{n,M} := c(n,M) = 4\cos^2 {\frac{\pi}{\nu + 1}}, \qquad \nu = \floor{\frac{n + M - 2}{M - 1}}.$$

Theorems \ref{HM_TP_DP} and \ref{GenHM} immediately imply the following statement.

\begin{theorem}\label{HM_L}
   Given a polynomial $f(x) = \sum_{i=1}^na_ix^{n-i}$, $a_i > 0$, and a positive integer $M$, $2 \leq M \leq n$, let
   $$  a_i a_{i + M - 1} \geq c_{n,M}a_{i - 1} a_{i + M}$$
    for all $i = 1, \dots, n - M$. Then $f(x)$ has no zeros in the sector $\mathbb{C}_{\frac{\pi}{M}}$. In, particular, if 
    $$ a_i^2 \geq \sqrt[M]{c_{n,M}} a_{i - 1} a_{i + 1}
   $$
    holds for all $i = 1, \dots, n - 1$, then $f(x)$ has no zeros in $\mathbb{C}_{\frac{\pi}{M}}$.
\end{theorem}

\begin{definition}\label{4.9}
    Given a polynomial $f(x) = \sum_{i = 0}^na_ix^{n-i}$, $a_i > 0$, we define its {\it log-concavity ratio} as
    \begin{equation*}
        \alpha(f) : = \min_{1 \leq i \leq n-1}\frac{a_i^2}{a_{i-1}a_{i+1}}. 
    \end{equation*}
   \end{definition}
The condition $\alpha(f) \geq 1$ implies that the coefficient sequence $\{a_i\}_{i=0}^n$ is log-concave.

Now we prove a more general statement. Let fix natural $M$ and define

    \begin{equation*}
        \alpha_{k}(f) := \min_{\substack{s \\ 1 \leq Ms + k \leq n - 1}} \frac{a_{Ms + k}^2}{a_{Ms + k - 1} a_{Ms + k + 1}},
    \end{equation*}
    where $k = 0, \ \ldots, \ M - 1$.
 
\begin{theorem}\label{NormalizationTh}
    Given a polynomial $f(x) = \sum_{i=0}^na_ix^{n-i}$, $a_i > 0$, and a positive integer $M$, $2 \leq M \leq n$, if
    \begin{equation*}
        \prod_{k = 0}^{M - 1} \alpha_{k}(f) \geq c_{n,M}
    \end{equation*}
    then $f(x)$ has no zeros in $\mathbb{C}_{\frac{\pi}{M}}$.
\end{theorem}

\begin{proof}
    Let ${\mathbf d} = (d_0, d_1, \dots, d_{M - 1})^T \in \R_+^M$ be a vector of positive real numbers. Using representation \eqref{dec}, we define
    \begin{equation*}
        f_{\mathbf d}(x) = \sum\limits_{k = 0}^{M - 1} d_k f_k(x).
    \end{equation*}
    Note that representation \eqref{dec} itself corresponds to the vector $(1, \ 1, \ \ldots, \ 1)^T$. It easy to see that
    \begin{equation*}
        H_M(f) \in \TP \iff \forall {\mathbf d}\in \R_+^M \ H_M(f_{\mathbf d}) \in \TP \iff \exists {\mathbf d}\in \R_+^M \ H_M(f_{\mathbf d}) \in \TP.
    \end{equation*}
        Indeed, this follows from the chain of equalities
        \begin{gather*}
            H_M(f_{\mathbf d}) \begin{pmatrix}
                         i_1 & i_2 & \cdots & i_k \\
                         j_1 & j_2 & \cdots & j_k
                     \end{pmatrix} =
            \left|\begin{matrix}
                d_{i_1}h_{i_1, j_1} & d_{i_1}h_{i_1, j_2} & \cdots & d_{i_1}h_{i_1, j_k} \\
                d_{i_2}h_{i_2, j_1} & d_{i_2}h_{i_2, j_2} & \cdots & d_{i_2}h_{i_2, j_k} \\
                \vdots & \vdots & \ddots & \vdots \\
                d_{i_k}h_{i_k, j_1} & d_{i_k}h_{i_k, j_2} & \cdots & d_{i_k}h_{i_k, j_k} 
            \end{matrix}\right| = \\
            = d_{i_1}d_{i_2}\dots d_{i_k}
            \left|\begin{matrix}
                h_{i_1, j_1} & h_{i_1, j_2} & \cdots & h_{i_1, j_k} \\
                h_{i_2, j_1} & h_{i_2, j_2} & \cdots & h_{i_2, j_k} \\
                \vdots & \vdots & \ddots & \vdots \\
                h_{i_k, j_1} & h_{i_k, j_2} & \cdots & h_{i_k, j_k} 
            \end{matrix}\right| = d_{i_1}d_{i_2}\dots d_{i_k}
            H_M(f) \begin{pmatrix}
                       i_1 & i_2 & \cdots & i_k \\
                       j_1 & j_2 & \cdots & j_k
                   \end{pmatrix}.
        \end{gather*}
    
    Consequently, we can formulate the following optimization problem:
    \begin{equation*}
        \begin{cases}
            \alpha(f_{\mathbf d}) \to \max \\
            d \in \R_+^M
        \end{cases}
    \end{equation*}
    where $\alpha(f_{\mathbf d})$ is the log-concavity ratio of the polynomial $f_{\mathbf d}$.
    Hence
    \begin{gather*}
        \alpha(f_d) = \min_{1 \leq i \leq n-1} \frac{a_i^2}{a_{i - 1}a_{i + 1}} \frac{d_{i {\rm \ mod} M}^2}{d_{(i - 1){\rm mod}M} d_{(i + 1){\rm mod}M}} = \\
        = \min \Biggl\{\min_{s} \frac{a_{Ms}^2}{a_{Ms - 1} a_{Ms + 1}} \cfrac{d_0^2}{d_{M - 1} d_1}, \min_{s} \frac{a_{Ms + 1}^2}{a_{Ms} a_{Ms + 2}} \cfrac{d_1^2}{d_0 d_2}, \dots \\ 
        \dots, \min_{s} \frac{a_{M(s+1) - 1}^2}{a_{M(s+1) - 2} a_{M(s+1)}}  \cfrac{d_{M - 1}^2}{d_{M - 2} d_0}\Biggr\} = \\ 
        = \min \figured{\alpha_{0}(f) \cfrac{d_0^2}{d_{M - 1} d_1}, \alpha_{1}(f) \cfrac{d_1^2}{d_0 d_2}, \ldots, \alpha_{M-1}(f) \cfrac{d_{M - 1}^2}{d_{M - 2} d_0}}
    \end{gather*}
    Obviously, for each ${\mathbf d} \in {\mathbb R}_+^M$,
    \begin{equation*}
        \alpha(f_d) \leq \left(\alpha_{0}(f) \cfrac{d_0^2}{d_{M - 1} d_1} \cdot \alpha_{1}(f) \cfrac{d_1^2}{d_0 d_2} \cdot \ldots \cdot \alpha_{M-1}(f) \cfrac{d_{M - 1}^2}{d_{M - 2} d_0}\right)^{\frac{1}{M}} = (\alpha_{0}(f) \alpha_{1}(f) \dots \alpha_{M-1}(f))^{\frac{1}{M}}.
    \end{equation*}
   Now we show that there is a solution $\hat{\mathbf d} = (\hat{d}_0, \hat{d}_1, \ldots, \hat{d}_{M - 1}) \in \R_+^M$, for which the equality is achieved.
    \begin{equation*}
        \hat{d}_s = \alpha_0^{k_{s0}}(f)\alpha_1^{k_{s1}}(f) \dots \alpha_{M - 1}^{k_{s, M - 1}}(f)
    \end{equation*}
    where $k_{ij}$ are entries of matrix
    \begin{gather*}
        K = \{k_{ij}\}_{i, j = 0}^{M - 1} \quad K = A^+ B \\
        A =
        \begin{pmatrix} 
            2  & -1 &  0 &  0 & \cdots &  0 & -1 \\
            -1 &  2 & -1 &  0 & \cdots &  0 &  0 \\
            0  & -1 &  2 & -1 & \cdots &  0 &  0 \\
            0  &  0 & -1 &  2 & \cdots &  0 &  0 \\
            \vdots & \vdots & \vdots & \vdots & \ddots & \vdots & \vdots \\
            0  &  0 &  0 &  0 & \cdots &  2 & -1 \\
            -1 &  0 &  0 &  0 & \cdots & -1 &  2 \\
        \end{pmatrix} \quad
         B = \frac{1}{M}
        \begin{pmatrix} 
            1 & 1 & 1 & 1 & \cdots & 1 & 1 \\
            1 & 1 & 1 & 1 & \cdots & 1 & 1 \\
            1 & 1 & 1 & 1 & \cdots & 1 & 1 \\
            1 & 1 & 1 & 1 & \cdots & 1 & 1 \\
            \vdots & \vdots & \vdots & \vdots & \ddots & \vdots & \vdots \\
            1 & 1 & 1 & 1 & \cdots & 1 & 1 \\
            1 & 1 & 1 & 1 & \cdots & 1 & 1  \\
        \end{pmatrix} - I,
    \end{gather*}
    where $I$ is identity matrix, $A^+$ is pseudoinverse of matrix $A$ and $M > 2$. If $M = 2$ then $A$ and $B$ are both reducated to
    \begin{gather*}
        A = 
        \begin{pmatrix} 
            2  & -2 \\
            -2 &  2
        \end{pmatrix} \quad
        B = \frac12
        \begin{pmatrix} 
            -1 &  1 \\
            1  & -1
        \end{pmatrix}.
    \end{gather*}
    From previous theorem if ${\alpha^ M(f_{\hat{d}}) \geq c_{n, M}}$ then $H_M(f_{\hat{d}}) \in TP$, and because of it ${H_M(f) \in \TP}$.  
\end{proof}

\begin{theorem}\label{min} Given the polynomial $f(x) = a_0x^n + \ldots + a_n$, $a_i > 0$. Let 
$$\left\lceil \frac{\ln 4}{\ln(\alpha(f))} \right\rceil < n, $$ 
and $\alpha(f) > 1$ Then zeros $f(x)$ do not lie in the sector ${\mathbb C}_{\frac{\pi}{M}}$, where $M$ is any positive integer satisfying

$$n > M \geq \left\lceil \frac{\ln 4}{\ln(\alpha(f))}\right\rceil. $$ 
In particular, $M$ can be chosen to be equal $\left\lceil \frac{7}{5\ln (\alpha(f))} \right\rceil$.
\end{theorem}
\begin{proof}
The inequality $4 > c_{n, M}$ implies that the condition
\begin{equation*}\frac{a_i^2}{a_{i-1}a_{i+1}} \geq \alpha (f) \geq 4^{\frac{1}{M}} > \sqrt[M]{c_{n, M}} \end{equation*}
by Theorem \ref{HM_L}, guarantees the desired localization. Solving the inequality $\alpha (f)\geq 4^{\frac{1}{M}}$ for $M$, we obtain
\begin{equation*} M \geq \frac{\ln 4}{\ln \alpha(f)} \then M \geq \ceil{\frac{\ln 4}{\ln \alpha(f)}}. \end{equation*}
The constant $\ceil{\frac{7}{5\ln \alpha(f)}}$ then follows from the rational approximation of $\ln 4$, namely \begin{equation*}\ln 4=1.386\dots <\frac{7}{5}.\end{equation*}
\end{proof}
\begin{example}
Consider the polynomial $f(z) = a_0z^{15} + a_1z^{14} + \dots + a_{15}$ defined recursively by
\begin{equation*}a_{0}=1,\quad a_{1}=1,\quad a_{k+1}=\frac{a_{k}^{2}}{\sqrt[3]{2}\,a_{k-1}}\quad (k=1,\dots ,14).\end{equation*}
Theorem \ref{min} guarantees that no zeros of $f$ lie in the cone $\CC_{\frac{\pi}{6}}$, even though $f$ is not Hurwitz-stable. Thus, our result provides sharper information on zero localization than the Cowling--Thron theorem.
\begin{figure}[H]
\centering
\includegraphics[width=0.4\linewidth]{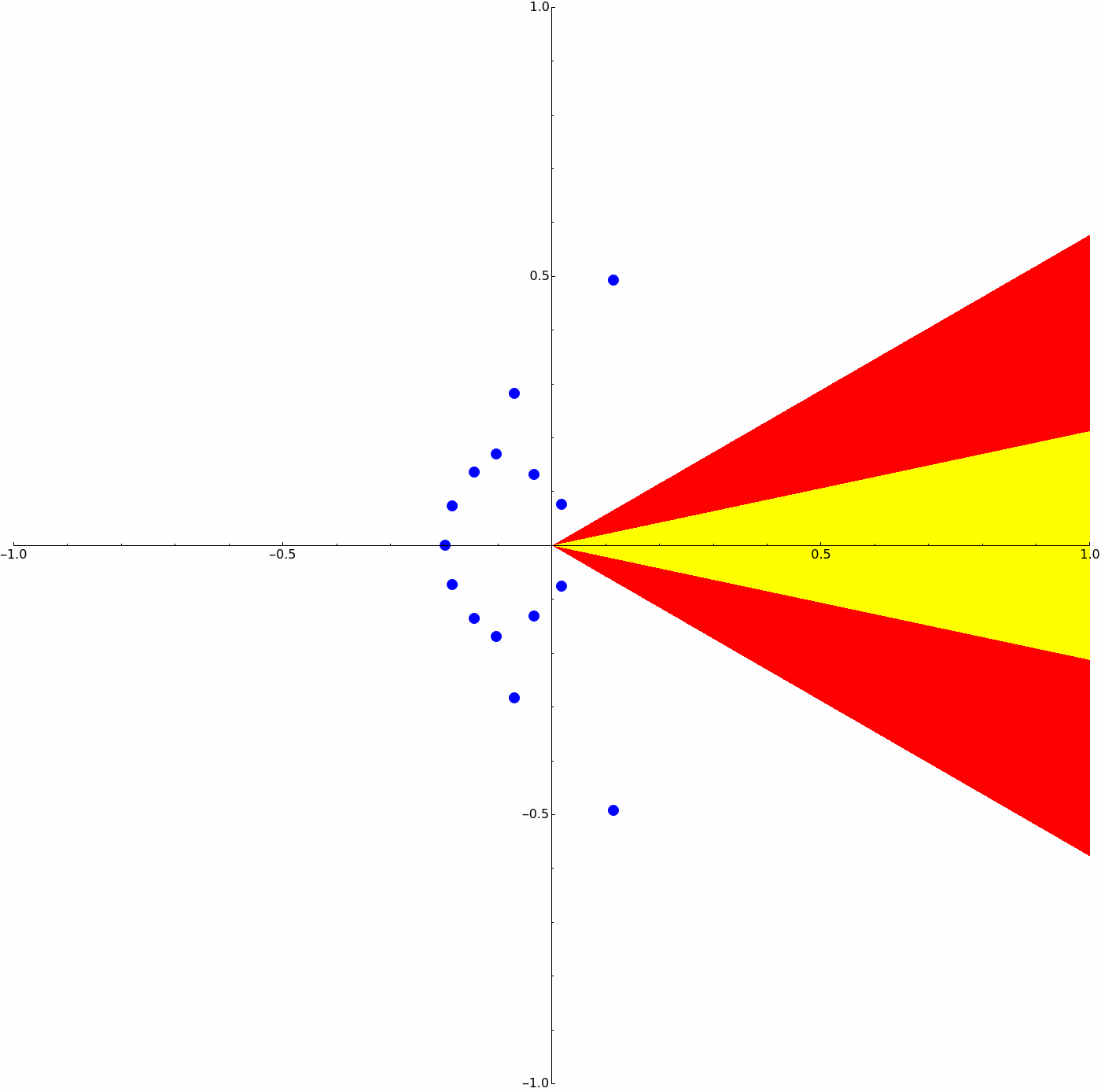}
\caption{Zero localization for $M = 6$, $\deg f = 15$, and $\alpha(f) = \sqrt[3]{2}$. The zeros of $f$ are shown in blue, the cone $\CC_{\frac{\pi}{6}}$ is shaded in red and yellow, and the subcone $\CC_{\frac{\pi}{15}}$ is shaded in yellow.} \label{fig:M6n15Zeroes} \end{figure}
\end{example}

\section{Polynomial compression and zero localization of lacunary polynomials}
Here, we consider the following problem: given an arithmetic with difference $M$ polynomial $f(x^M)$, where its zeros are localized?
It is convenient to give an answer in the following terms.
\begin{definition}
    Given an arithmetic polynomial 
$$f(x) = a_0x^n + a_Mx^{n-M} + \ldots + a_{\lfloor\frac{n}{M} \rfloor M}, $$
 its {\it compression} $c(f)(x)$ is a polynomial with $\deg(c(f)) = \left\lfloor \frac{\deg(f)}{M}\right\rfloor = \left\lfloor \frac{n}{M}\right\rfloor$, defined by:
$$c(f)(x) := a_0x^{\left\lfloor \frac{n}{M}\right\rfloor} + a_Mx^{\left\lfloor \frac{n}{M}\right\rfloor - 1} + \ldots + a_{\lfloor\frac{n}{M} \rfloor M}. $$ 
\end{definition}
Let $x_1, \ \ldots, \ x_{\left\lfloor \frac{n}{M}\right\rfloor} \in {\mathbb C}$ be zeros of $c(f)$. The identity $f(x) \equiv c(f)(x^M)$ implies an easy formula for zeros $z$ of $f$:
$$z = |x_j|^{\frac{1}{M}}e^{i\frac{\arg(x_j) + 2\pi k}{M}}, \qquad k = 0, \ \ldots, \ M-1, \qquad j = 1, \ \ldots, \ \left\lfloor \frac{n}{M}\right\rfloor.$$
Zeros of an arithmetic polynomial $f(x)$ can be easily localized, if its compression $c(f)(x)$ have all negative zeros: $x_1, \ \ldots, \ x_{\left\lfloor \frac{n}{M}\right\rfloor} < 0$. Then all zeros of $f(x)$ lie on the set of $M$ rays from the origin:
    $$z = |x_j|^{\frac{1}{M}}e^{i\theta}, \qquad \mbox{where} \qquad \theta = \frac{\pi}{M} + \frac{2 \pi k}{M}, \qquad k = 0, \ \ldots, \ M-1.$$

Hence we  deduce
\begin{theorem}\label{comp}
        Let a polynomial $f(z)$ admits $M$-interlaced factorization:  $f(z) = p(z) g(z^M) = (p_0 z^k + p_1 z^{k - 1} + \ldots + p_k) (g_0 (z^M)^l + g_1 (z^M)^{l - 1} + \ldots + g_l)$ with positive coefficients $p_i$ and $g_j$. If
        \begin{equation*}
            p_i p_{i +  M - 1} \geq c_{k, M} \cdot p_{i - 1}p_{i + M} \ \textnormal{ and} \ g_j^2 \geq 4 g_{j - 1}g_{j + 1}
        \end{equation*}
        for $i = 1, \ldots, k - M$ and $j = 1, \ldots, l - 1$, then the polynomial $f(z)$ has no zeros in sector $\CC_{\frac{\pi}{M}}$.
        \begin{proof}
            The proof immideately follows from Theorem \ref{HM_L} and Theorem A from \cite[p. 327]{HUT}.
        \end{proof}
\end{theorem}

\begin{note}
For the arithmetic polynomial $g(x) = f(x^M)$, we have $K = 1$, and the total positivity of $H_M(f)$ reduces to the total positivity of the Toeplitz matrix associated with the compressed polynomial $c(f)$. This relationship admits a natural geometric interpretation. By Theorem~\ref{H1}, when $H_1(c(f))$ is totally positive, the zeros of $c(f)$ are strictly negative, which implies that all zeros of $g(x)$ have arguments $\frac{(2k+1)\pi }{M}$ for $k = 0, \dots, M - 1$.
\end{note}

    \begin{example}
        Consider the polynomial
        \begin{gather*}
            f(x) = \sum\limits_{k = 0}^{21} a_k x^{21 - k} = \\
            = x^{21} + 3 x^{20} + 9 x^{19} + 35 x^{18} + 51 x^{17} +  \\
            + 99 x^{16} + 259 x^{15} + 273 x^{14} + 363 x^{13} + 657 x^{12} + \\
            + 528 x^{11} + 528 x^{10} + 657 x^9 + 363 x^8 + 273 x^7 + \\ 
            + 259 x^6 + 99 x^5 + 51 x^4 + 35 x^3 + 9x^2 + 3 x + 1.
        \end{gather*}
        This polynomial admits $M$-interlaced factorization
        \begin{gather*}
            f(x) = g(x^3) p(x) = ((x^3)^4 + 8 (x^3)^3 + 16 (x^3)^2 + 8 x^3 + 1) \times \\
            \times (x^9 + 3 x^8 + 9 x^7 + 27 x^6 + 27 x^5 + 27 x^4 + 27 x^3 + 9 x^2 + 3 x + 1).
        \end{gather*}
        We observe that
        \begin{equation*}
            \frac{p_i p_{i + 2}}{p_{i - 1} p_{i + 3}} = 3, \quad \frac{g_j^2}{g_{j - 1} g_{j + 1}} = 4
        \end{equation*}
        for all possible $i$ and $j$, however 
        \begin{equation*}
            \min_{1 \leq i \leq \deg f - 3} \frac{a_i a_{i + 2}}{a_{i - 1} a_{i + 3}} = \frac{8541}{6512} \approx 1.31158
        \end{equation*}
        which is insufficient for applying Theorems \ref{HM_L} and \ref{NormalizationTh}. Hence, applying Theorem \ref{comp} we obtain the following results on zero localization (see Figure 2).
        \begin{figure}[H]
        \centering
        \includegraphics[width=0.4\linewidth]{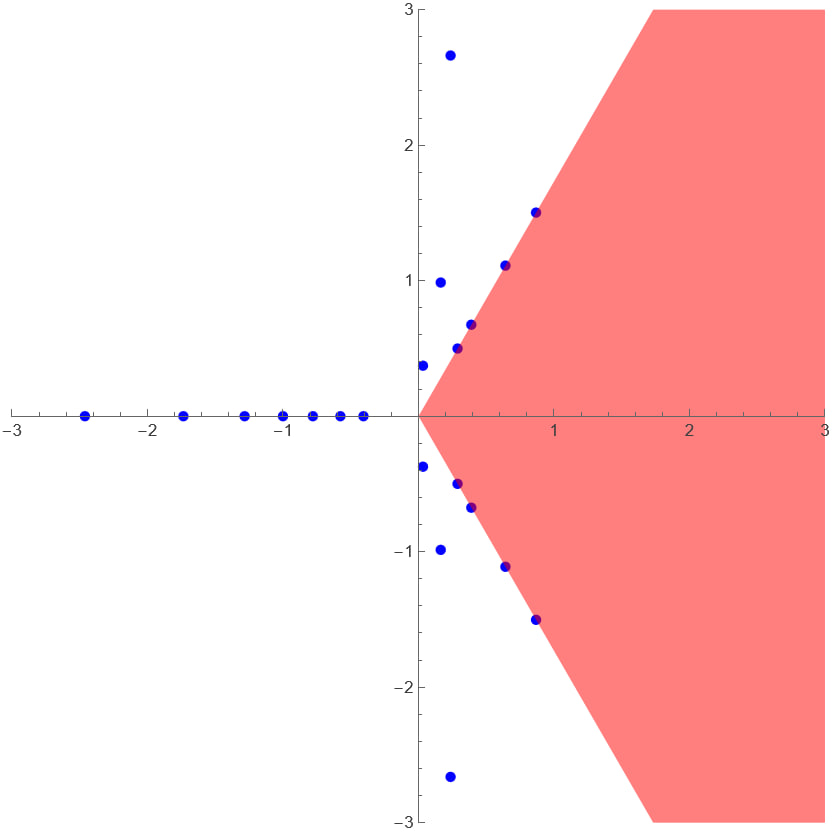}
        \caption{Localization of zeros of $f(x)$. The zeros are shown in blue, the forbidden sector $\CC_{\frac{\pi}{3}}$ is shaded in red.} \label{fig:M3n21Zeroes} \end{figure}
\end{example}

\section{Applications}
Finally, we demonstrate the utility of these localization bounds by applying them to evaluate the stability boundaries of Caputo fractional-order differential equations and fractional Kessler-type control loops. Here, sectorial stability dictates the system's asymptotic behavior.
\subsection{Systems of linear differential equations with fraction derivatives}

Let $ {\mathbf A}\in \R^{n \times n}$, $x: \R \to \R^n$, $0 < \alpha < 1$ and
    \begin{equation}\label{FDerivative}
        D^{\alpha} x(t) = {\mathbf A} x(t), \quad x(0) = x_0,
    \end{equation}
where $D^{\alpha}$ is Caputo derivative
\begin{equation*}
    D^{\alpha} x(t) := \frac{1}{\Gamma(\ceil{\alpha} - \alpha)} \int\limits_0^t\frac{x^{(\ceil{\alpha})}(\tau)}{(t - \tau)^{\alpha + 1 - \ceil{\alpha}}} d\tau, \quad \alpha \in \R^+ \setminus \NF
\end{equation*}

The following definitions were given by Matignon (see \cite[p. 966, Definition 3]{MAT}).
\begin{definition}
    The system \ref{FDerivative} is said to be:
    \begin{enumerate}
        \item[-] stable, if for every initial value $x_0$ there exists $a > 0$ such that for all  $t \geq 0$  $\norm{x(t)} < a$;
        \item[-] asymptotically stable, if
       \begin{equation*}
            \lim\limits_{t \to +\infty} \norm{x(t)} = 0.
        \end{equation*}
    \end{enumerate}
\end{definition}

In the same work \cite[p.~966, Theorem~2]{MAT}, the authors established a generalization of classical stability criteria for ordinary differential systems. In our notation, this result takes the following form:
\begin{theorem}
    Denote $\sigma({\mathbf A})$ the spectrum of ${\mathbf A}$, i.e. the set of all zeros of its characteristic polynomial. Then the system \ref{FDerivative} is
    \begin{enumerate}
        \item[-] stable if and only if
        \begin{equation*}
            \sigma({\mathbf A}) \cap \CC_{\frac{\pi}{2}\alpha} = \varnothing 
        \end{equation*}
        and if $z \in \partial \CC_{\frac{\pi}{2}\alpha}$ then $z$ is a simple zero of the characteristic polynomial of $\mathbf A$;
        \item[-] asymptotical stable if and only if
        \begin{equation*}
            \sigma({\mathbf A}) \cap \overline{\CC_{\frac{\pi}{2}\alpha}} = \varnothing 
        \end{equation*}
    \end{enumerate}
\end{theorem}

In their direct form, Theorems~\ref{GenHM}, \ref{HM_TP_DP}, and~\ref{NormalizationTh} can be applied for any $\alpha \leq \frac{2}{M}$. 

\subsection{Control systems}

Kim \& al. \cite{KIM} discovered stability conditions for Kessler's control systems 

\begin{center}
    \begin{tikzpicture}[auto, >=stealth, node distance=0.2cm and 0.4cm]
    
        %%%%%%%
        \tikzstyle{block} = [draw, rectangle, minimum height=3.5em, minimum width=2.5em, line width=0.6pt]
        \tikzstyle{sum} = [draw, circle, minimum size=1.4em, inner sep=0pt, line width=0.6pt]
        \tikzstyle{input} = [coordinate]
        \tikzstyle{output} = [coordinate]
    
        %%%%%%%
        \node [input] (in) {};
        \node [sum, right=of in] (sum1) {};
        \node [block, right=of sum1] (b1) {$\frac{1}{T_n s}$};
        
        \node [sum, right=of b1] (sum2) {};
        \node [block, right=of sum2] (b2) {$\frac{1}{T_{n-1} s}$};
        
        \node [right=of b2, node distance=0.1cm] (d1) {$\dots$};
        
        \node [sum, right=of d1] (sum3) {};
        \node [block, right=of sum3] (b3) {$\frac{1}{T_2 s}$};
        
        \node [sum, right=of b3] (sum4) {};
        \node [block, right=of sum4] (b4) {$\frac{1}{T_1 s}$};
        \node [output, right=of b4, node distance=1cm] (bout) {};
        \node [output, right=of bout, node distance=1cm] (out) {};
    
        \foreach \s in {sum1, sum2, sum3, sum4} {
            \draw [line width=0.3pt] (\s.north) -- (\s.south);
            \draw [line width=0.3pt] (\s.west) -- (\s.east);
        }
    
        %%%%%%%
        
        \draw [->] (in) -- node [left=0.3cm of in] {$r(t)$} (sum1);
        \node [below left=of sum1, xshift=0.5cm, yshift=0.2cm, scale=0.8] {$+$};
        
        \draw [->] (b1) -- (sum2);
        \node [below left=of sum2, xshift=0.5cm, yshift=0.2cm, scale=0.8] {$+$};
        
        \draw [->] (b2) -- (d1);
        \draw [->] (d1) -- (sum3);
        \node [below left=of sum3, xshift=0.5cm, yshift=0.2cm, scale=0.8] {$+$};
        
        \draw [->] (b3) -- (sum4);
        \node [below left=of sum4, xshift=0.5cm, yshift=0.2cm, scale=0.8] {$+$};
    
        \draw [-] (b4) -- (bout);
        \draw [->] (bout) -- node [right=0.3cm of out] {$y(t)$} (out);
    
        % Узел разветвления на выходе
        \node [circle, fill, inner sep=1pt, right=of b4, node distance=0.5cm] (branch) {};
    
        %%%%%%%%%%
        
        \draw [->] (branch.center) -- ++(0, 0.8) -| (sum4.north);
        \draw [->] (sum1) -- (b1);
        \node [above left=of sum4, xshift=0.4cm, yshift=-0.4cm, scale=0.8] {$-$};
        
        \draw [->] (branch.center) -- ++(0, 1.4) -| (sum3.north);
        \draw [->] (sum2) -- (b2);
        \node [above left=of sum3, xshift=0.4cm, yshift=-0.4cm, scale=0.8] {$-$};
        
        \draw [->] (branch.center) -- ++(0, 2.0) -| (sum2.north);
        \draw [->] (sum3) -- (b3);
        \node [above left=of sum2, xshift=0.4cm, yshift=-0.4cm, scale=0.8] {$-$};
        
        \draw [->] (branch.center) -- ++(0, 2.6) -| (sum1.north);
        \draw [->] (sum4) -- (b4);
        \node [above left=of sum1, xshift=0.4cm, yshift=-0.4cm, scale=0.8] {$-$};
    
    \end{tikzpicture}
\end{center}

The overall transfer function of this system is
\begin{equation*}
    G(s) = \frac{1}{(T_n T_{n - 1} \cdots T_2 T_1) s^n + (T_n T_{n - 1} \cdots T_2) s^{n - 1} + \dots + (T_n T_{n - 1}) s^2 + T_n s + 1}.
\end{equation*}

For Kessler-type systems, it is assumed that $T_{i + 1} > T_i > 0$ for all $i = \overline{1, n - 1}$. Theorems~\ref{HM_TP_DP} and \ref{NormalizationTh} can then be applied to analyze fractional Kessler-type systems in which the standard integrator blocks $\frac{1}{T_i s}$ 
are replaced by fractional-order blocks $\frac{1}{T_i s^{2/M}}$ with positive integer $M$.

\end{document}